\documentclass[10pt,reqno]{amsart}
\usepackage[margin=1.5in]{geometry}
\usepackage{graphicx}

\usepackage{indentfirst,csquotes}

\usepackage{amssymb,amsthm,amsmath}
\usepackage{xcolor,paralist,hyperref,fancyhdr,etoolbox}
\newtheorem{theorem}{Theorem}

\newtheorem{lemma}{Lemma}

\hypersetup{ colorlinks=true, linkcolor=black, filecolor=black, urlcolor=black }

\usepackage{lipsum}

\begin{document}
\title{A Full Affirmative Proof of Swanepoel's Conjecture on Penny Graphs}
\author{Naveen Stewart}
\date{\today}
\email{npstewart18@gmail.com}
\maketitle

\begin{abstract}
    In 2009, Swanepoel proposed the following problem: determine the largest number of edges in a triangle-free penny graph for $n \ge 1$ vertices. Is this quantity $\lfloor 2n - 2 \sqrt{n} \rfloor$? Here, a penny graph is the contact graph between points where all pairwise distances are at least 1, and 2 points at distance 1 are connected by an edge. We prove this conjecture and the $\lfloor 2n - 2 \sqrt n \rfloor$ bound unconditionally. The result is Lean 4 formalized and Palomar registered.
\end{abstract}

\section{Introduction}

We prove the following unconditionally:

\begin{theorem}
    For $n \ge 1$, the maximum number of edges in a triangle-free penny graph on $n$ vertices is $\lfloor 2n - 2 \sqrt n \rfloor$.
\end{theorem}

This proof resolves Swanepoel's Conjecture \cite{1} unconditionally. The proof is Lean 4 formalized and Palomar registered.

\section{Related Work}

The original conjecture was proposed in \cite{1}. Work from \cite{2} proves an upper bound of approximately $\lfloor 2n - 1.65 \sqrt n + O(1)\rfloor$ for triangle-free penny graphs. The full bound with coefficient $-2$ has remained unproven. We prove it in this work as well as provide Lean 4 formalization of the result.

\section{Preliminaries}

For notation, within a graph or subgraph, let $n$ denote the number of vertices. Let $m$ denote the number of edges.

Label $B$ as a maximal cyclic biconnected block in the original penny graph, specified in context. Take the following notation with respect to counts inside of a single block, which is later chosen.

Call a rhombus track \textit{terminal} if one or both of its endpoint is a $m$-gon for $m \ge 5$. Call it \textit{ordinary} if both endpoints reach the exterior of the graph. Each track is either terminal or ordinary.

Call a bounded $m$-gon for $m \ge 5$ a \textit{defect}.

Let $f$ count defects. Let $t$ count ordinary tracks. Let $p$ count terminal tracks.

Let $q$ count all crossings. Note how $q$ equals the number of interior bounded rhombi as well.

Let $r$ count crossings between two terminal tracks. 

For ordinary track $u$, let $s_u$ denote the number of crossings between $u$ and terminal tracks.

Write $K = p - 2f$. Note how $K \ge 0$.

Define $N(x) = \lfloor \frac{x^2}{4} \rfloor$ where $x \in \mathbb{Z}$.

Once a block $B$ is cut into sides, label those sides $L$ and $R$, and use $p_i$ where $i \in \{L, R\}$ to denote the number of terminal tracks in that half. In general, using the subscript $i$, $L$ or $R$ refers to the count in a half.

Let $D_i$ denote the number of terminal tracks crossing through a cut in side $i$, with one defect endpoint in $i$. Let $o_i$ denote the number of terminal tracks crossing the cut in side $i$ without a defect endpoint in $i$.

Call a terminal track in $i$ an anchor if it has at least one defect endpoint in $i$.

\section{Proof of Theorem 1}

In the interior of the triangle-free penny graph, bounded faces are either rhombi or $k$-gons for $k \ge 5$. Our approach to the general proof counts crossings between tracks. A track starts at a given edge in the penny graph. It proceeds by connecting along rhombi. If the initial edge has one bounded face which is a rhombus, then the parallel edge in that rhombus becomes part of the same track. This process continues along rhombi and only ends under one of two conditions. The first is where one edge part of the track has a bounded face which is a $k$-gon for $k \ge 5$. The second is where one edge has an unbounded face on the exterior of the graph. A track is terminal if at least one of its endpoints is a $k$-gon for $k \ge 5$. Otherwise, that track is ordinary. Call the spine of the track the connection between the midpoints of the parallel sides included in the track. Call each parallel side a \textit{carried edge} of the track.

First, note how the two angles in any rhombus, call them $\theta_1, \theta_2$, satisfy $60^\circ< \theta_1, \theta_2 < 120^\circ$. Let $d$ be the length of a diagonal in the rhombus. This is proven from:
\[1 < d^2 = 1^2 + 1^2 - 2 \cos \theta\]
\[\frac{1}{2} > \cos \theta \implies 60^\circ < \theta\]
Equality can not occur as this generates a triangle, which prevents $\theta = 60^\circ$. Having one angle $\theta_2 > \theta_1$ where $\theta_2 \ge 120^\circ$ contradicts this earlier bound.

Consider some track edge $e_0$ and its perpendicular unit normal $n_0$. Moving in a given direction along the track, call the carried edges $e_1, e_2, ...$, and consider the unit crossing normal, that which connects midpoints of $e_j$ and $e_{j+1}$. Call the crossing normals $c_1, c_2, ...$, and note that $|\angle (n_0, c_j)| < 30^\circ$. The proof follows from $c_j$ and the two edges forming the rhombus with $e_j$ and $e_{j+1}$ being parallel, which by the angle requirements on $\theta_1, \theta_2$ forces $|\angle (n_0, c_j)|$ at each step to be strictly less than $30^\circ$ throughout the track. This fact combines with the following lemma to limit track motion.

\subsection{Intermediate Lemmas}

\begin{lemma}
    Tracks are simple, cross each other at most once, and no three cross pairwise.
\end{lemma}

\begin{proof}
    For a track to self cross, it would need to return as part of a cycle. This is not possible, as each crossing normal strictly increases distance in a fixed direction. Therefore tracks are simple.

    If two tracks crossed at two points $P, Q$, orient the tracks from $P$ to $Q$. Along either track, the vector $Q - P$ is a sum of steps deviating less than $30^\circ$ from the fixed normal of each track. So $Q - P$ is within $30^\circ$ of that normal. The two fixed normals would therefore need to be within $60^\circ$ of one another. This contradicts the smaller angle lower bound between the initial tracks, and therefore no such $P, Q$ exist.

    Suppose three tracks could cross pairwise. Consider the angles of their three carried edges modulo $180^\circ$. As the gap between the three angles sums to $180^\circ$, at least one of the three differences is at most $60^\circ$. However, the gap between any two of them is strictly greater than $60^\circ$. This yields a contradiction.
\end{proof}

If two ordinary tracks cross, we may apply the following lemma.

\begin{lemma}
    Two crossing ordinary tracks $u, v$ satisfy $s_u + s_v \le p - 2f$.
\end{lemma}

\begin{proof} The upper bound of $p$ is immediate, as only $p$ terminal tracks exist in the block. We show that at least 2 terminal tracks per defect cross neither of the two ordinary tracks.

First, take the angles of the exterior normals of a given defect (those which point outwards at each exterior edge). We claim that in any half-open $180^\circ$ interval, where the angles are taken modulo $360^\circ$, there are at least 2 normals contributing their angles to that interval. Suppose not and it were possible to place only one normal within that $180^\circ$ interval. This is equivalent to fixing an order around the defect edges with the same gap, as there is a $90^\circ$ rotation between normals and their edges. Use a counterclockwise order in this case.

\textbf{Case 1:} suppose the defect is an $m$-gon where $m$ is even. Then the number of remaining normals in the other $180^\circ$ interval is odd. Order the remaining edges by increasing angle. Call them $e_0, ..., e_{m-2}$. Note how:
\[\sum_{k = 0}^{m-2} e_k = -e_{m-1}\]
\[\left| \sum_{k=0}^{m-2} e_k \right| = |-e_{m-1}| = 1\]
Take $e_0, ..., e_{m-2}$ by extreme pairs going inwards. Note how $e_0 + e_{m-2}$ bisects the minimal interval containing all edge angles. Let $R = e_0 + e_{m-2}$ and $P$ be the sum of all $m - 3$ other remaining edges. We have $|R + P|^2 = |R|^2 + 2 P \cdot R + |P|^2 > |P|^2$ and $|R + P|^2 > |P|^2$ as $R \cdot P > 0$. Repeating between pairs ends with the very innermost vector, with magnitude 1. Therefore $|R + P| > 1$, which yields a contradiction as the sum of vectors must have magnitude 1 by the earlier analysis.

\textbf{Case 2:} suppose the defect is an $m$-gon where $m$ is odd. The same argument from before applies, except there is no single innermost vector, and instead a pair $e_j$ and $e_{j+1}$. We claim that the angle gap between the two is less than $120^\circ$.

In proving this, we generalize that the gap between any two consecutive boundary edge angles in the original defect is less than $120^\circ$. Suppose otherwise. Let the two edges in order be $AB$ and $BC$. If the angle between the edge vectors is $120^\circ$ or higher, then the smaller angle between the two is $60^\circ$ or lower. Then $AC \le 1$, yielding contradiction. Therefore the gap has to be less than $120^\circ$.

Let the angle gap between $e_j$ and $e_{j+1}$ be $g$. As the original unordered angle gaps are all less than $120^\circ$, the ordered gaps are under the same constraint. Therefore $g < 120^\circ$ as a result. As a result:
\[|e_j + e_{j+1}|^2 = 1^2 + 2 (e_j \cdot e_{j+1}) + 1^2 = 2 + 2 \cos g > 2 + 2 \cos 120^\circ = 1\]
This yields the same contradiction as in Case 1 and shows that 2 edge angles must be in any $180^\circ$ interval. This therefore also applies to edge normals by the translation.

The tracks from $u$ and $v$ separate the block into sectors. In a given sector $S$, in order for a terminal track with defect endpoint in $S$ to cross $u$ or $v$, normal $n$ of the defect side from which the track originates must be within $30^\circ$ of the angle of the crossing vectors, those parallel to 2 adjacent sides of the rhombus where $u$ and $v$ cross. Let this crossing normal parallel to the carried edges of $u$ be called $d_u (S)$, and the normal parallel to the carried edges of $v$ be called $d_v (S)$. Note how the shorter angle between $d_u (S)$ and $d_v (S)$ is at most the largest angle in the crossing rhombus, which is less than $120^\circ$.

Take some normal $n$ from a defect in $S$ and suppose that it crosses $u$ or $v$. We require $| \angle (n, d_u (S)) | < 30^\circ$ or $| \angle (n, d_v (S)) | < 30^\circ$. Together with angle $\theta < 120^\circ$ between $d_u (S)$ and $d_v (S)$ gives an interval $30^\circ + \theta + 30^\circ < 180^\circ$ as a necessary condition for $n$ crossing $u$ or $v$. Take the interval of angles excluding this $180^\circ$ interval with respect to each sector $S$. For each defect, the earlier proof shows that for any $180^\circ$ interval, at least 2 normals from the defect are in that interval. Note how for each defect, these 2 normals may not leave the sector through crossing, and therefore each defect contributes 2 non-crossing normals. These normals are distinctly chosen, as $n$ and $-n$ may not both be in the same half-open $180^\circ$ interval, where $-n$ has the angle from one endpoint which are antipodal.

This gives $2f$ non-crossing terminal tracks when taken across all sectors. Therefore $s_u + s_v \le p - 2f$.
\end{proof}

This argument generalizes to a cut version of the block. Take some ordinary track $u$ where $s_u$ is maximized. Take a side $i$, and call each of its terminal tracks with at least one defect endpoint in $i$ anchors. Let $D_i$ count anchors which cross through the spine of $u$. Once the cut is made, partition $B$ by not considering the carried edges of $u$. Let $o_i$ count terminal tracks through $u$ which do not have a defect endpoint in half $i$. Note how:
\begin{equation}
    D_i + o_i = s_u
\end{equation}
We claim the following.

\begin{lemma}
    For any non-anchor crossing terminal track $v$, the number of anchors that the half of $v$ in $i$ crosses is at most $p_i - 2f_i - D_i$.
\end{lemma}

\begin{proof}
    Note how there are $p_i$ total eligible anchors to cross. An extension of the argument from Lemma 2 where $d_v (S)$ must be within $30^\circ$ of any normal $n$ part of an anchor crossing $v$ gives an upper bound of $p_i - 2 f_i$. Note how as $v$ crosses $u$ and any anchor counted as part of $D_i$ crosses $u$, the result from Lemma 1 gives that no such anchor crosses $v$, therefore reducing the upper bound to $p_i - 2 f_i - D_i$. Note how those anchors counted as part of $2 f_i$ and those from $D_i$ can be made disjoint, as the angle interval for those normals crossing $u$ and $v$ spans less than $180^\circ$.
\end{proof}

Let $k_i = p_i - 2f_i$

\begin{lemma}
    In half $i$, we have $D_i \le 0.9 k_i$.
\end{lemma}

\begin{proof}
    For a side $i$, let $B_i$ count the number of anchor endpoints along the boundary, including the region along the cut made by $u$ achieving the maximum $s_u$ terminal crossings. Call this region the \textit{bank} of the side. Call an anchor for which both endpoints are defects a \textit{join}, and let $J_i$ count them in side $i$. Write:
    \[\sigma_i = \sum_F (\deg (F) - 4)\]
    taken across all bounded faces in $i$.

    First note that counting endpoints yields $p_i = B_i + J_i$. Similarly counting endpoints at defects gives $4f_i + \sigma_i = B_i + 2 J_i$. Write:
    \[2k_i = 2(p_i - 2 f_i) = 2B_i + 2 J_i - 4 f_i = B_i + \sigma_i\]
    Further note how $f_i \le \sigma_i$ as each defect has at least 5 sides. So:
    \[B_i = 4 f_i + \sigma_i - 2 J_i \le 5 \sigma_i - 2J_i \le 5 \sigma_i\]
    Combine this with $2k_i = B_i + \sigma_i$ to obtain:
    \[\frac{6}{5} B_i \le B_i + \sigma_i = 2k_i\]
    \[B_i \le \frac{5}{3} k_i\]
    Now, we introduce a counting mechanism to bound $D_i$ based off of $B_i$. Consider the mapping:
    \[m(a, b) = \begin{cases}
        b - a \quad \text{$ab$ is part of an anchor}\\
        0 \quad \text{otherwise}
    \end{cases}
    \]
    where $a, b$ are points. Apply this mapping to side $i$. We claim that the result is bounded.

    First note how within a rhombus, opposite edges sum to 0 displacement under the mapping if they are part of an anchor. If they are not part of an anchor, both count as 0 and the result is unchanged. Within a defect, sum the vectors counterclockwise. All edges are counted and the result is therefore bounded as well. From each defect, take each of its tracks and sum a single one of their carried edge vectors per track at each endpoint. Among those originating from a defect, their individual sum is 0. For each track, if it is a join, then the two endpoint vectors cancel. If an endpoint is at the boundary, it is counted alongside all other such endpoint vectors. As the original defects sum to 0, and the only ones that cancel are joins, the remaining endpoint vectors which are equivalent to those at the boundary also sum to 0, and therefore the boundary remains bounded.

    After this mapping is applied, consider the remaining bank. Let $X$ be the sum of remaining displacement vectors which were part of an anchor crossing the bank. The number of such vectors is $D_i$. Let $|X|$ be total displacement. Take a fixed horizontal direction along the bank, chosen as that perpendicular to the original carried edge of $u$ which formed the cut. Write $v = (1, 0)$ as a horizontal unit vector. Note how:
    \[|X| \ge X \cdot v\]
    If $X$ counts $n$ displacement vectors, then the motion in the fixed horizontal is at least $\cos 30^\circ = \frac{\sqrt 3}{2}$ in that direction at each step, as the vector deviates by at most $30^\circ$ from the original carried edge normal. Therefore, for $n$ displacement vectors the motion is at least $\frac{\sqrt 3}{2} n$. Here, $n = D_i$. Therefore:
    \[|X| \ge X \cdot v \ge \frac{\sqrt 3}{2} D_i\]
    From the Triangle Inequality with $|\sum_i v_i| \le \sum_i |v_i|$, we have:
    \[B_i - D_i \ge |X| \ge X \cdot v \ge \frac{\sqrt 3}{2} D_i\]
    as the counted boundary edges equals $B_i$ subtracting those along the bank. Therefore:
    \[B_i \ge \left(1 + \frac{\sqrt 3}{2}\right) D_i\]
    The earlier bound $B_i \le \frac{5}{3} k_i$ gives:
    \[D_i \le \frac{\frac{5}{3} k_i}{1 + \frac{\sqrt 3}{2}} = (0.89316397...) k_i \le 0.9 k_i\]
    
\end{proof}

Now, we show a bound on $r + f$.

\begin{lemma}
    In block $B$, we have $r + f \le 0.2379 K^2$. Note how $0.2379 = (0.39)(0.61)$.
\end{lemma}

\begin{proof}
    Take some collection $Y$ of defects, where for each join, exactly 0 or 2 of its endpoint defects are in $Y$. Label the size of $Y$ as $f$. Retain only the tracks incident to $Y$. We prove this lemma via induction on the size $f$.

    Write $R = r + f$. Have $B$ count exterior endpoints of those terminal tracks originating from a defect in $Y$. Let $J$ count the number of joins included in $Y$. Let $L$ count the number of remaining terminal defect sides from $Y$. We again have $p = B + J$. Further $L = B + 2 J$. Let $m$ denote the number of sides of a given defect. We have:
    \[2K = 2p - 4f = 2B + 2J - (B + 2J - \sum_F (m - 4)) = B + \sum_F (m - 4)\]
    Apply the mapping $m(a, b)$ onto the graph. Each rhombus has area at least $\frac{\sqrt 3}{2}$. It can be shown via an argument on the sector around each point in a bounded $m$-gon and radius of 0.5 that each defect has area at least $\frac{\sqrt 3}{2}$. Let $A$ denote the signed area of the mapped graph's outer walk. We have:
    \[A \ge \frac{\sqrt 3}{2} r + \frac{\sqrt 3}{2} f = \frac{\sqrt 3}{2} R\]
    as each crossing of two terminal tracks is kept via the mapping, alongside each defect in $Y$. Split the mapped outer walk into loops, each of length $\ell$ around their boundaries. Note:
    \[B = \sum_i \ell_i, \qquad A = \sum_i A_i\]
    Within each loop, an isoperimetry bound gives $A_i \le \frac{\ell^2}{4 \pi}$. Note how:
    \[A = \sum_i A_i \le \frac{1}{4 \pi} \sum_i \ell^2 \le \frac{1}{4 \pi} B_i^2\]
    With the earlier bound, we have:
    \[\frac{\sqrt 3}{2} R \le A \le \frac{B^2}{4 \pi}\]
    \[R \le \frac{B^2}{2 \sqrt 3 \pi}\]
    This proves Lemma 5 for $B \le \frac{8 K}{5}$. This follows from:
    \[R \le \frac{B^2}{2 \sqrt 3 \pi} \le \frac{\frac{64}{25} K^2}{2 \sqrt 3 \pi} = (0.23523366...)K^2 \le 0.2379 K^2\]
    For $B > \frac{8 K}{5}$, the earlier count gives:
    \[2K = B + \sum_F (m - 4)\]
    So:
    \[\frac{5}{4} B > 2K = B + \sum_F (m - 4)\]
    \[B > 4 \sum_F (m - 4)\]
    Now consider the number of exterior ends contributed to $B$ for each defect. For $m \ge 6$, we have:
    \[4(m - 4) - m = 3m - 16 \ge 2\]
    Therefore the contribution is less than $4(m - 4)$. Therefore, some $m = 5$ defect must exist for the earlier bound to hold. For $m = 5$, we have:
    \[4(m - 4) - m = 3m - 16 = -1\]
    meaning that for at least one $m = 5$ defect, all 5 of its terminal tracks reach the exterior and count towards $B$ as a result. Call such a pentagon an \textit{isolated pentagon}.

    We now claim a general bound on the number of defect normals within a $120^\circ$ interval of at most $m - 3$. Suppose $m - 2$ could all be contained in a single half-open $120^\circ$ interval. If this were possible, then shifting the interval slightly such that no normal is at the very endpoint of that interval is possible as well.

    \textbf{Case 1:} $m \ge 6$. Take the bisector $b$ of this interval where $|b| = 1$. Note how for each normal $n$ in the interval, $n \cdot b = \cos \theta > \cos 60^\circ = \frac{1}{2}$. The sum of these normals is therefore greater than $\frac{m - 2}{2}$. Let $n_j$ for $j \in \{1, ..., m\}$ be the normals. There are 2 normals outside of the interval, each contributing at least $-1$ to the overall count. So:
    \[\sum_j n_j \cdot b > \frac{m - 2}{2} - 1 - 1 = \frac{m}{2} - 3 \ge 0\]
    \[\sum_j n_j \cdot b > 0\]
    However, because the boundary closes we have $\sum_j n_j = 0$. Therefore:
    \[\sum_j n_j \cdot b = 0 > 0\]
    This contradiction shows that no $m - 2$ normals fit in the same interval of this width. Therefore, $m - 3$ is an upper bound on this amount.

    \textbf{Case 2:} $m = 5$. Take some vertex $V$ of the pentagon. Label the others clockwise as $A, B, C, D$. Note how $\angle AVB, \angle BVC, \angle CVD < 60^\circ$ as otherwise the diagonals are less than or equal to 1, either forming a triangle or contradicting separation for a penny graph. Therefore $\angle AVD \le \angle AVB + \angle BVC + \angle CVD < 180^\circ$. As these three angles span the interior angle, this implies that the pentagon is convex. Further, it follows $\angle AVD > 60^\circ$ as otherwise $AD \le 1$. Gaps between normals are less than $120^\circ$ by the argument in the proof of Lemma 2 as well.

     Suppose $m - 2 = 3$ normals could fit in a single $120^\circ$ interval. Label the extreme normals $a, b$, and note $a + b = ce$ for $c > 1$ and $|e| = 1$ is the angle bisector. For the middle normal, call it $t$ and note how $e \cdot t > 0$, implying $|ce + t - e| > 1$.

     Take the remaining 2 normals outside of the interval. Call them $-u$ and $-v$. Note how $-u$ and $-v$ straddle $-e$, and therefore $u$ and $v$ straddle $e$. Bisector $u + v$ has strictly greater dot product with $e$ than $u$ does with $u + v$. Therefore:
     \[|u + v - e|^2 = |u + v|^2 - 2(u + v) \cdot e + |e|^2\]
     \[< |u + v|^2 - 2 (u + v) \cdot u + |u|^2\]
     \[= |u + v - u|^2 = |v|^2 = 1\]
     Therefore $|u + v - e| < 1$. However:
     \[a + b = ce, \qquad a + b - u - v + t = 0\]
     \[u + v = ce + t\]
     So:
     \[|u + v - e| = |ce + t - e| < 1\]
     However, we showed $|ce + t - e| > 1$ earlier. This contradiction implies no $m - 2$ normals can be in the same $120^\circ$ interval.

     Previously, we showed that for $B > \frac{8 K}{5}$, there must exist some isolated pentagon in $Y$. Call this isolated pentagon $F$. Let $Y' = Y \setminus \{F\}$. Each of the 5 tracks are disjoint. These tracks cut the interior of $B$ into exactly 5 sectors. We show that the number of crossings between $F$ and those unique terminal tracks, call this quantity $c(F, Y')$ is at most $2L' - 6 f' - J'$.

     For each sector, label it $S$. Going counterclockwise, label the track above it as $0^\circ$, that below it as $-g$. Further label the track counterclockwise to $0^\circ$ as $a$, and the track clockwise to $-g$ as $-g - b$. Take some normal $n$ belonging to a defect in $S$. We now construct two intervals, call them $I_1$ and $I_2$, such that if $n$ crosses $0^\circ$ and $a$, or if it crosses $-g$ and $-g - b$, then the angle of $n$, call it $\theta$, satisfies $\theta \in I_1 \cap I_2$. If $n$ crosses exactly one track from $F$, then $\theta \in I_1 \cup I_2$. Note how crossing in the counterclockwise direction implies that a track may not cross either $-g$ or $-g - b$. Similarly, in the clockwise direction, the track may not again cross either $0^\circ$ or $a$, as this requires repeating a track crossing which Lemma 1 prevents. Further, no track from $S$ may cross 3 tracks from $F$. Doing so implies that the crossing normals of all three tracks from $F$ are within an interval of $90^\circ$, which is prevented by the $120^\circ$ restriction. The crossing angles below refer to the necessary angles of $n$ for crossing:
     \begin{table}[h]
         \centering
         \begin{tabular}{c|cc}
              First Track & First Crossing & Both Crossings \\
              \hline \\
              $0^\circ$ & $(60^\circ, 120^\circ)$ & $(60^\circ + a, 120^\circ)$ \\
              $-g$ & $(240^\circ - g, 300^\circ - g)$ & $(240^\circ - g, 300^\circ -g - b)$
         \end{tabular}
     \end{table}

     For $a, b \ge 60^\circ$, take $I_1 = [60^\circ, 180^\circ)$ and $I_2 = [180^\circ, 300^\circ)$. In this case, the intersection contains no double crossings as in the setup, and all crossings occur between $60^\circ$ and $300^\circ$.
     
     Otherwise, reflect the setup such that $a < 60^\circ$. For this setup, take $I_1 = [a, a + 120^\circ)$ and $I_2 = [a + 60^\circ, a + 180^\circ)$. Note how:
     \begin{equation}
         a + b + g \ge 180^\circ
     \end{equation}
     as otherwise 4 normals fit in an interval of $180^\circ$ which contradicts the earlier angle restriction. Further:
     \begin{equation}
        a + g \ge 120^\circ
     \end{equation}
     from the requirement of no three normals in an interval of $120^\circ$.
     
     From (3):
     \[a < 60^\circ, \qquad a + 180^\circ \ge 300^\circ - g\]
     satisfies all first crossings with the union of $I_1$ and $I_2$.
     
     Double crossings with first track $0^\circ$ are satisfied via $I_1 \cap I_2 = [a + 60^\circ, a + 120^\circ)$. Double crossings for first track $-g$ are accounted for based on:
     \[a + 60^\circ \le 240^\circ - g, \qquad a + 120^\circ \ge 300 - g - b\]
     The lower bound follows from $a < 60^\circ$ and $g < 120^\circ$. The upper bound follows from (2).

     For each sector, take these intervals $I_1, I_2$ depending on $a, b$. For each defect, it follows that at most $2 (m - 3)$ tracks may cross $F$, as the two intervals can be divided into two of width $120^\circ$, which by the earlier proof places an upper bound $m - 3$ on normals in that interval. Let $H$ count normals with angles in the union of these intervals, where those in the intersection are counted two times. From the necessary condition, we have:
     \[H \le \sum 2(m -3)\]
     Now consider each of $J'$ joins. If a join connects two defects in the same sector, then it contributes at least 1 to the count $H$, as the endpoint normals are antipodal. If it connects with 1 distinct crossing between sectors, then it contributes at least 2 to $H$. If it connects with 2 distinct crossings between 3 sectors, then it contributes at least 4 to $H$. Either way, the overcount is at least 1. Therefore:
     \[c(F, Y') + J' \le H \le \sum 2(m - 3)\]
     Note how the RHS is $2L' - 6 f'$. It follows that:
     \[c(F, Y') \le 2 L' - 6 f' - J'\]
     \[= 2 B' + 4 J' - 6 f' - J'\]
     From $K' = p' - 2 f'$, we have:
     \[c(F, Y') \le 2 B' + 3 J' - 6 f'\]
     \[= 3 K' - B'\]
     Remove $F$ from the count. Have $K' = K - 3$ and $B' = B - 5$. Therefore:
     \[R - R' = 1 + c(F, Y') \le 1 + 3 K' - B' = 3K - B - 3 < 3 K - \frac{8 K}{5} - 3 = 1.4 K - 3\]
     \[\le 0.2379 (K^2 - (K-3)^2)\]
     Using the inductive hypothesis $R' \le 0.2379 (K - 3)^2$, which is true for empty $Y$ where $R = 0$, gives the induction across any $f$. This implies at any step that $R \le 0.2379 K^2$ which completes the proof.
\end{proof}

In half $i$, let $R_i$ be the sum of $f_i$ and the number of anchor-anchor crossings in half $i$.

\begin{lemma}
    If $D_i \ge 0.39 k_i$, then $R_i \le D_i (k_i - D_i)$.
\end{lemma}

\begin{proof}
    For $0.39 k_i \le D_i \le 0.61 k_i$, Lemma 5 gives $D_i (k_i - D_i) - 0.2379 k_i^2= (D_i - 0.39k_i)(0.61k_i - D_i) \ge 0$, and Lemma 6 holds. Assume $D_i > 0.61 k_i$.

    \textbf{Crossings Between Two Pentagons:} we wish to bound the number of crossings between two isolated pentagons. Between 2 isolated pentagons, at most 4 crossings are permitted, as by the $2 (m - 3)$ proof in Lemma 5. We wish to improve this bound to 3 where both isolated pentagons have two tracks reaching the bank of the cut.

    Crossing the cut requires boundary normals in a $60^\circ$ interval. Let this interval be $(0^\circ, 60^\circ)$. Number each of the pentagons' normals based on the outward cycle. The two tracks which cross must be from adjacent edges, which follows from the $120^\circ$ bound as in Lemma 5. Number these tracks first. Let their angles be $a, b$ where $a, b \in (0^\circ, 60^\circ)$. We form angle bins as follows:
    \[(c_0, c_1, c_2, c_3, c_4) = (0^\circ, 0^\circ, 120^\circ, 180^\circ, 240^\circ)\]
    where the notation $(60x)^\circ$ denotes that the angle is in $((60x)^\circ, (60x + 60)^\circ)$. The previous bins can be shown to be the only eligible ones based on the consecutive angle gap bounds.

    The angles of the normals may differ, but these bins remain the same. To count crossings, fix one pentagon and consider the other. For some $i$, the second pentagon lies in the sector between tracks $i - 1$ and $i$ of the first, where the tracks are taken modulo 5 as well. If the second pentagon lies between tracks $i-1$ and $i$, refer to its sector as sector $i$.

    A similar angular argument as in Lemma 5 forces the following maximum number of crossings. Here, bin $x$ denotes the maximum number of crossings between tracks of the second pentagon in bin $x$ and the tracks from the first pentagon.

    \begin{table}[h]
        \centering
        \begin{tabular}{c|ccccc}
             Sector & Bin 0 & Bin 2 & Bin 3 & Bin 4 & Total\\
             \hline \\
             0 & 0 & 2 & 1 & 0 & 3\\
             1 & 0 & 1 & 0 & 1 & 2\\
             2 & 0 & 0 & 1 & 2 & 3\\
             3 & 1 & 0 & 0 & 1 & 3\\
             4 & 1 & 1 & 0 & 0 & 3
        \end{tabular}
    \end{table}
    
    In the table, bin 0 accounts for two tracks in the second pentagon. This casework finishes the earlier claim.

    \textbf{Applying the Pentagon Count:} let $\ell$ count isolated pentagons sending exactly two tracks to the bank. Place all other defects in $Y$. Write $y$ as the number of bank crossings within $Y$ (tracks originating from defects in $Y$ which cross the cut). Have $\sigma_Y = \sum (m - 4)$ across defects in $Y$.

    Isolated pentagons contribute exactly 5 terminal tracks which are not overcounted to $p_i$. They contribute exactly 1 each to $f_i$. Therefore they contribute exactly 3 to $k_i$. Denote with subscript $Y$ when a quantity refers only to the collection from $Y$. Note that:
    \begin{equation}
        D_i = 2 \ell + y
    \end{equation}
    \begin{equation}
        k_i = 3 \ell + k_Y
    \end{equation}
    We now bound crossings within $Y$.
    
    \textbf{Setup for Bounds:} the sum of sides of defects in $Y$ is $4 f_Y + \sigma_Y$. Any join accounts for 2 of these sides. Counting gives:
    \begin{equation}
        k_Y = 4 f_Y + \sigma_Y - J - 2 f_Y = 2 f_Y + \sigma_Y - J
    \end{equation}
    \begin{equation}
        B_Y = 2 k_Y - \sigma_Y
    \end{equation}
    We seek to prove the following three bounds:
    \begin{equation}
        y \le 4 \sigma_Y - k_Y
    \end{equation}
    \begin{equation}
        2y \le \sigma_Y + k_Y
    \end{equation}
    \begin{equation}
        \frac{9}{5} y \le 2 k_Y - \sigma_Y
    \end{equation}
    
    \textbf{Bounds on Contributing Tracks:} now denote the bank crossing interval as $(-30^\circ, 30^\circ)$. Intervals $I_1 = [-90^\circ, 30^\circ)$ and $I_2 = [-30^\circ, 90^\circ)$ contain the angle of any potentially crossing track normal two times. For a $m$-gon, let $x$ count the number of actual crossings, and $u$ count the number of normals in $I_1 \cup I_2$. As each interval is $120^\circ$, we have $x \le m - 3$. Union of intervals gives $u + x \le 2 (m - 3)$.

    For a pentagon with 2 crossing tracks, we have $u = x = 2$. If such a pentagon is in $Y$, which may occur if it is not isolated, the pentagon must have a join. At most 2 may cross, so the join must be outside the union of these intervals. In general, two pentagons which each have a join endpoint must have at least one such normal outside of the union of intervals

    For faces in $Y$ where $m \ge 6$, we have $x \le m - 3 \le 3m - 14$. These bounds give:
    \[y \le \sum (3m - 14) + J = 4 \sigma_Y - k_Y\]
    The term $J$ comes from the double count as endpoints are antipodal. As each join contributes only one end to the union of intervals, we have $\sum u \ge y + J$. This gives:
    \[2y \le 2 \sum (m - 3) - J = \sigma_Y + k_Y\]
    This proves (8) and (9).

    Apply the mapping $m(a, b)$ to $Y$. The displacement argument from Lemma 4 gives:
    \[B_Y - y \ge |X| \ge X \cdot v \ge y \cos 30^\circ\]
    \[B_Y \ge \left( 1 + \frac{\sqrt 3}{2} \right) y\]
    \[B_Y \ge \left( 1 + \frac{\sqrt 3}{2} \right) y \ge \frac{9}{5} y\]
    Combining this bound with (7) gives (10).

    \textbf{Bounding Area with Bank Length:} apply the same $m(a, b)$ mapping again to $Y$. Denote $A$ as the signed area of a walk around the boundary. Let $v$ be the length of the bank. Have $L$ be the remaining length in the walk.

    The unit normals of the bank edge are in an interval $I$ with width $60^\circ$. Define the region $W$ as follows:
    \[W = \left\{w \in \mathbb{R}^2: |w| \le 1, w \cdot n \le \frac{1}{3} \forall n \in I\right\}\]
    where each $n$ is in the interval $I$ regardless of if a bank normal corresponds to it. We claim that:
    \begin{equation}
        4 |W| A \le \left( L + \frac{v}{3} \right)^2
    \end{equation}
    Assume $A > 0$ as otherwise the bound holds immediately. Scale $W$ by some $t > 0$ to match the horizontal width of the walk. Translate the walk so that the leftmost and rightmost points align with $tW$. At horizontal coordinate $x$, choose $w = (x, s)$ on $tW$ as follows: construct a line segment vertical to $x$ where $(x, s_{min})$ and $(x, s_{max})$ are the two endpoints of the segment passing through $tW$. If in the walk the edge moves to the right, choose point $(x, s_{min})$. If it moves to the left, choose point $(x, s_{max})$. On a vertical edge, choose either.

    Let $P = (x, y)$ move around the closed outer walk. At each point, choose $w = (x, s)$. Write $d \ell$ as arclength for $P$ on the outer walk. Each unit tangent is $\frac{(dx, dy)}{d \ell}$. Rotating the tangent by $90^\circ$ gives the unit normal, so:
    \[n\text{ } d \ell = (dy, -dx)\]
    Taking dot product with $(x, s)$ gives:
    \[(w \cdot n) d \ell = x \text{ } dy - s \text{ } dx\]
    As $w \in tW$, we have $w \cdot n \le t$ on those edges not on the bank. For those on the bank, we have $w \cdot n \le \frac{t}{3}$. Integrating gives:
    \[\oint (x \text{ } dy - s \text{ } dx) \le t L + \frac{t}{3} v\]
    By use of Green's Theorem, we have that:
    \[\oint x \text{ } dy = A\]
    Now consider the area of $W$. Take some $x$ coordinate strictly between the endpoints. Avoid those coordinates on vertices. For every pass to the right, the corresponding pass to the left contributes the opposite endpoint $s_{max}$. Therefore:
    \[(s_{max} (x) - s_{min} (x)) dx\]
    accounts for a single $x$ value if there is a single left and right pass. This gives:
    \[\oint -s \text{ } dx \ge |tW| = t^2 |W|\]
    as each pass contributes the area of a vertical section of $tW$. It is an inequality as the same section may be counted multiple times. Putting this together gives:
    \[t \left( L + \frac{v}{3} \right) \ge \oint (x \text{ } dy - s \text{ } dx) \ge A + t^2 |W| \ge 2t \sqrt{ A |W|}\]
    \[\left( L + \frac{v}{3} \right)^2 \ge 4 A |W|\]
    which gives (11).

    Set $\lambda = \frac{1}{3}$ and $\eta = \frac{\pi}{6}$. Note that $W$ consists of a sector of radius $\lambda$ and angle $2 \eta$, two right triangles of legs $\lambda$ and $\sqrt{1 - \lambda^2}$, and a radius 1 sector of angle $2(\pi - \eta - \arccos \lambda)$. This gives:
    \[|W| = \eta \lambda^2 + \lambda \sqrt{1 - \lambda^2} + \pi - \eta - \arccos \lambda > 1.757\]
    Set $\alpha = \frac{\sqrt 3}{2}$. We have:
    \[4 \alpha \cdot 1.757 \cdot 0.1644 > 1\]
    therefore:
    \[\frac{A}{\alpha} \le 0.1644 \left(L + \frac{v}{3}\right)^2\]
    This gives an extension of (11) using rounded coefficients rather than $|W|$ that we use to bound the signed area.

    \textbf{Combining Bounds:} at each crossing, label as one of three categories. The first is crossings where both tracks are from isolated pentagons crossing the cut at two tracks. Count this as $X$. The second is where one track is from an isolated pentagon crossing the cut at two tracks while the other is from $Y$, counted as $M$. Crossings from two defects in $Y$ are counted as $Z$. Add the count of isolated pentagons crossing the cut at two tracks to $X$. Add the count from defects part of $Y$ to $Z$. Have $R = R_i$. Note how:
    \begin{equation}
        R = X + Z + M
    \end{equation}
    The three crossing restriction between two isolated pentagons each reaching the cut at two locations gives:
    \begin{equation}
        X \le \ell + \frac{3 \ell (\ell - 1)}{2} \le \frac{3 \ell^2}{2}
    \end{equation}
    To have an upper bound on $M$ use the bounds from Lemma 5. We have:
    \[M = \sum_F c(F, Y) \le \ell (3k_Y - B_Y)\]
    \[M \le \ell (k_Y + \sigma_Y)\]
    If $k_Y = 0$, Lemma 6 holds, so assume otherwise.

    With these individual bounds for $X$ and $M$, we wish to form a bound on $R$. First, apply a mapping where for each anchor in $Y$, its carried edges remain at full length, while for those in the isolated pentagons with two bank crossings, each carried edge has length halved.

    Let $A$ denote the signed area of the outer walk after this second mapping. The resulting graph remains bounded. The area is scaled based on the edge scaling. Summing the signed area gives:
    \[\frac{X}{4} + \frac{M}{2} + Z \le \frac{A}{\alpha}\]
    where $\alpha$ previously established a lower bound on the area of a single bounded face.

    Each isolated pentagon with two crossings at the bank contributes 5 edges to the boundary. Each edge gives $\frac{1}{2}$ to the perimeter. For the anchors in $Y$, the contribution to the perimeter is $2 k_Y - \sigma_Y$ where $y$ are from the bank and each is a contribution of 1 to the perimeter. The weighted perimeter is therefore $B^\star = \frac{5 \ell}{2} + 2k_Y - \sigma_Y$. The bank has length $v = 2 \ell + y$ before the earlier mapping, and $\ell + y$ after it. The return length is $L = B^\star - v$. So:
    \[L + \frac{v}{3} = B^\star - \frac{2 v}{3}\]
    This gives:
    \[R = \left( \frac{X}{4} + \frac{M}{2} + Z \right) + \frac{3 X}{4} + \frac{M}{2} \le c \left( B^\star - \frac{2 v}{3} \right)^2 + \frac{9 \ell^2}{8} + \frac{\ell (k_Y + \sigma_Y)}{2}\]
    where $c = 0.1644$. Divide both sides by $k_Y^2$ and put $\rho = \frac{\ell}{k_Y}$, $x = \frac{y}{k_Y}$ and $H = \frac{\sigma_Y}{k_Y}$. We have:
    \[\frac{R}{k_Y^2} \le U(\rho, x, H) = \frac{9 \rho^2}{8} + \frac{(1 + H) \rho}{2} + c\left( \frac{11 \rho}{6} + 2 - H - \frac{2 x}{3} \right)^2\]
    For fixed $\rho, x$, both the values $\frac{D_i}{k_Y}$ and $\frac{k_i}{k_Y}$ are fixed. Therefore, varying $H$ only affects the upper bound. Lowering $H$ by $\Delta \ge 0$ reduces $\frac{(1 + H) \rho}{2}$ by $\frac{\rho \Delta}{2}$ and increases $\frac{11 \rho}{6} + 2 - H - \frac{2 x}{3}$ by $\Delta$. The value already is at least $\frac{11 \rho}{6}$ as:
    \[2 - H \ge \frac{9 x}{5}\]
    This value squared therefore gains:
    \[\frac{11 c \rho \Delta}{3} \ge \frac{\rho \Delta}{2}\]
    and the upper bound is therefore nonincreasing with respect to $H$ as a result. So set:
    \[H_0 (x) = \max \left\{ \frac{1 + x}{4}, 2x - 1 \right\}\]
    Within the original bound, fix $\rho$ and let $x$ vary. Note how:
    \[\frac{D_i (k_i - D_i)}{k_Y^2} = (x + 2 \rho) (1 + \rho - x)\]
    We have:
    \[\frac{R}{k_Y^2} \le U(\rho, x, H_0 (x))\]
    The desired gap which we show is nonnegative is:
    \[G(\rho, x) = (2 \rho + x) (1 + \rho - x) - U(\rho, x, H_0 (x))\]
    Consider $x \in [0.61 - 0.17 \rho, \frac{4}{5}]$. Split this interval at $x = \frac{5}{7}$ where the formula for $H_0 (x)$ changes. Note how $G$ is concave on both sides of $x = \frac{5}{7}$. Checking at each of these endpoints yields the following.
    \begin{table}[h]
        \centering
        \begin{tabular}{ccc}
             $x$ & Lower bound on $G$ & $H_0 (x)$ used \\
             \hline \\
             $0.61 - 0.17 \rho$ & $0.38 \rho^2 - 0.053 \rho + 0.004$ & $\frac{1 + x}{4}$ \\ \\
             \hline \\
             $\frac{5}{7}$ & $0.32 \rho^2 - 0.089 \rho + 0.0068$ & $\frac{3}{7}$ \\ \\
             \hline \\
             $\frac{4}{5}$ & $0.32 \rho^2 - 0.123 \rho + 0.036$ & $\frac{3}{5}$
        \end{tabular}
    \end{table}

    Note how at each endpoint, $G$ is nonnegative regardless of $\rho$. This implies:
    \[\frac{R}{k_Y^2} \le U(\rho, x, H_0 (x)) \le (2 \rho + x)(1 + \rho - x) = \frac{D_i (k_i - D_i)}{k_Y^2}\]
    \[R \le D_i (k_i - D_i)\]
\end{proof}

\subsection{Application to a Halved Block}

We claim the following, later used directly for proving Theorem 1.

\begin{lemma}
    For every pairwise disjoint collection of ordinary tracks $A$ in block $B$, the following holds:
    \begin{equation}
        r + f + \sum_{u \in A} s_u \le N(K + |A|)
    \end{equation}
    where $s_u$ denotes the number of crossings between ordinary track $u$ and terminal tracks.
\end{lemma}

\begin{proof}
    Suppose the lemma fails for some number of blocks over any triangle-free penny graph. Take $B$ to be the block among these with the least defects. Let $s = \max_{u \in A} s_u$ for $|A| = a > 0$. Otherwise set $s = 0$. We first look at cases of $s$ in terms of $K$.

    \textbf{Case 1:} $0 \le s \le 0.5 K$. First take $0 \le s \le 0.5 K$. By expanding each of the floor functions, it can be shown that:
    \begin{equation}
        N(K + a) - as = s(K - s) + N(K + a - 2s)
    \end{equation}
    By Lemma 5, we have:
    \[r + f \le 0.2379 K^2 \le \frac{K^2}{4}\]
    which implies:
    \[r + f \le \left\lfloor \frac{K^2}{4} \right\rfloor\]
    as $r + f$ is an integer. Note how:
    \[N(K + 1) - N(K) = \left\lceil \frac{K}{2} \right\rceil\]
    We have:
    \[r + f \le N(K)\]
    \[s \le \left\lfloor \frac{K}{2} \right\rfloor\]
    where the last inequality comes from $s$ being an integer. Therefore, extending $r + f + js \le N(K + j)$ to $r + f + (j+1) s \le N(K + j + 1)$ for $j \in \{0, ..., a - 1\}$ successively establishes $r + f + as \le N(K + a)$. As $as \ge \sum_{u \in A}s_u$, this gives (14).

    \textbf{Case 2:} $0.5K < s \le 0.61 K$. For $0.5 K < s \le 0.61 K$, we have $s (K - s) \ge 0.2379 K^2$. Combining this with (15) and the bound $r + f \le 0.2379 K^2$ from Lemma 5 again results in (14) for this case.

    \textbf{Case 3:} $s > 0.61 K$. For some track $u$ where $s_u = s$, divide $B$ along this track. Collapse each of the cut rhombi by removing the carried edges of $u$, forming two halves.

    Let $z$ count terminal tracks with a defect endpoint in each half. Note that:
    \[D_i + o_i = s\]
    \[D_L + D_R = s + z\]
    \[k_L + k_R = K + z\]
    From Lemma 3, a non-anchor crossing terminal track has at most $b_i = k_i - D_i$ crossings with anchors in side $i$. If on both halves we have $D_i \ge 0.39 k_i$, then:
    \[R_i \le D_i (k_i - D_i) = D_i b_i\]
    \[r + f = \sum_{i \in \{L, R\}} \left( R_i + \sum_v s_i (v) \right)\]
    where $s_i (v)$ counts the number of crossings of non-anchor crossing tracks on a given side with other terminal tracks. We have $s_i (v) \le b_i$ so:
    \[r + f = \sum_{i \in \{L, R\}} \left( R_i + \sum_v s_i (v) \right) \le \sum_{i \in \{L, R\}} (D_i + o_i) b_i\]
    \[= \sum_{i \in \{L, R\}} s b_i = s (K - s)\]
    Combining this inequality with (15) gives (14).

    The remaining case is where at least one half has $D_i < 0.39 k_i$. If one side has no defects, then setting $D_i = s$ and $k_i = K$ extends the argument.

    In the remaining case, we claim that at least one half satisfies $D_i \ge 0.39 k_i$. Otherwise:
    \[D_L, D_R < 0.39 k_i\]
    \[\frac{s}{K} > 0.61\]
    \[\frac{s + z}{K + z} > 0.61\]
    which is a contradiction as $s +z = D_L + D_R < 0.39 (k_L + k_R) = 0.39 (K + z)$.

    Therefore, exactly one half has $D_i < 0.39 k_i$. Label this half $L$. The other half has $D_R \ge 0.39 k_R$.

    Within $L$, write $d = D_L$, $k = k_L$ and $b = k - d$. We claim that $o_L \ge k - 2d$. Suppose otherwise. From Lemma 4 we have $D_R \le 0.9 k_R$. If $o_L = s - d < k - 2d$, then $k_R < K - s$ as $z \le d$. This gives:
    \[s = d + D_R - z < 0.39 K + 0.51 k_R < 0.39 K + 0.51 (K - s)\]
    which is a contradiction of $s > 0.61 K$.

    Now take any of these $k - 2d$ non-anchor crossing tracks. In side $L$, each such track is an ordinary track from the bank of the cut to the exterior. Let $A$ be the set of chosen non-anchor crossing tracks. We claim that:
    \[R_L + \sum_{u \in A} s_L (u) \le N(k + |A|)\]
    Note how the side $L$ consists of separate cyclic biconnected blocks, possibly connected by single edges. Call each single edge a \textit{bridge} in the penny graph. Each single edge does not contribute to any of the quantities in the inequality. Each cycle formed in $L$ has strictly less defects than $B$ had. Therefore, given that $B$ is minimal to contradict (14), we have that (14) applies to any such block in $L$.

    For cyclic block $C$, let $A_C$ be the set of chosen tracks in $C$. Have $k_C = p_C - 2 f_C$. Have $R_C$ count defects $f_C$ and anchor-anchor crossings. We have:
    \[R_L + \sum_{u \in A} s_L (u) = \sum_C \left( R_C + \sum_{u \in A_C} s_C (u) \right)\]
    \[\le \sum_{C} N(k_C + |A_C|)\]
    \[\le N \left( \sum_C k_C + \sum_C |A_C| \right)\]
    \[\le N(k + |A|)\]
    This choice of $k - 2d$ tracks gives $R_L + \sum_{u \in A} s_L (u) \le N(k + k - 2d) = N(2b_L) = b_L^2$. This accounts for the chosen $k - 2d$ tracks. For the other non-anchor crossing tracks, we use the bound from Lemma 3. This gives the upper bound:
    \[b_L^2 + (o_L - (k - 2d)) b_L = (d + o_L) b_L = s b_L\]
    which combined with (15) and the upper bound from side $R$ gives (14). This exhausts the final case.
\end{proof}

Construct set $S$ of ordinary tracks. Let $v = |S|$. Define $Q (S)$ as:
\[Q(S) = r + \sum_{u \in S} s_u + e(S)\]
where $e(S)$ counts crossings within $S$. The goal is showing $Q(S) + f \le N(K + v)$.

When $S$ is disjoint, Lemma 7 gives the goal immediately.

When $S$ is not disjoint, start by removing two tracks $u, w$ that cross each other to form $S' = S \setminus \{u, w\}$. We first bound $Q(S) - Q(S')$. Note how $u, w$ do not affect $r$. By Lemma 2, at most $p - 2f = K$ terminal track crossings with $u$ or $w$ are removed. By Lemma 1, at most $v - 2$ of the other ordinary tracks may cross $u$ or $w$. The crossing between $u$ and $w$ contributes 1. So:
\[Q(S) - Q(S') \le (r - r) + K + (v - 2 + 1) = K + v - 1\]
Note that:
\[N(x) - N(x - 2) = x - 1\]
Setting $x = K + v$ gives:
\[Q(S) - Q(S') \le N (K + v) - N(K + v - 2)\]
Remove crossing pairs from $S$ until the set is disjoint. Let $S_0$ be the final disjoint set. Let $v_0 = |S_0|$. Summing the prior inequality gives:
\[Q(S) - Q(S_0) \le N(K + v) - N(K + v_0)\]
By Lemma 7, we have:
\[Q(S_0) + f \le N(K + v_0)\]
This gives:
\[Q(S) + f \le N(K + v)\]
After restoring $S$ progressively from $S_0$, $t$ ordinary tracks are in $S$. We have $Q(S) = q$. Therefore:
\[q + f \le N(K + t)\]
Write $T = p + t$ as the total number of tracks. A track going through $a$ graph edges has $a - 1$ steps through rhombi. Summing $a - 1$ over all tracks gives the $m - T$ steps as each edge corresponds to one track. Each rhombus gives 2 steps, so $m - T = 2q$. Euler's formula gives:
\[n - m + (q + f) = 1\]
\[n = m - q - f + 1 = q + T + 1 - f\]
Set $x = K + t = T - 2f$ and note that:
\[n = (q + f) + x + 1\]
For $\delta = 2n - m$, we have:
\[\delta = x + 2\]
Substituting into the bound gives:
\[n \le (q + f) + x + 1 \le  N(x) + x + 1\]
\[= N(x + 2) = N(\delta) \le \frac{\delta^2}{4}\]
Now:
\[n \le \frac{\delta^2}{4}\]
\[4n \le \delta^2\]
\[2 \sqrt n \le \delta\]
\[2 \sqrt n \le 2n - m\]
\[m \le 2n - 2 \sqrt n\]
As $m$ is an integer, we have:
\[m \le \lfloor 2n - 2 \sqrt n \rfloor\]
For disconnected components, this bound sums. For components connected by bridges, the summed bound holds based on adding the square roots. Blocks sharing a cut vertex have the edge counts add. The vertex count is $a + b - 1$, where $\sqrt a + \sqrt b - 1 \ge \sqrt{a + b - 1}$. At a single vertex $m = 0$.

This gives the upper bound. The lower bound has been established using a square lattice for all $n$.

\section{Lean 4 Formalization}

The previous argument is Lean 4 formalized. The formalization is accessible from its Palomar registration: \url{https://palomar-registry.org/entry?id=PALOMAR-2026-11-27-000007&version=1}.

\section{Conclusions and Implications}

This proof shows that among all triangle-free penny graphs, the maximum number of edges is $\lfloor 2n - 2 \sqrt n \rfloor$. Consequently, in any penny graph where $m \ge \lfloor 2n - 2 \sqrt n \rfloor + 1$, there must be a triangle in the penny graph. A possible extension to this problem is asking for the maximum number of edges where a certain number of triangles is allowed in the penny graph. Similar methods may be applied to the general matchstick graph case.

\section{AI Use Statement}

The previous derivation and mathematical proof was created and written entirely without AI assistance. Once that proof was completely written into a manuscript, then that manuscript was given to an LLM (GPT 6 through Codex) for writing the Lean 4 formalization of the argument. No edits were made to the existing argument during that time, and the result was still a non-AI-assisted proof combined with AI-generated Lean 4 script verifying it.

\end{document}